\documentclass[12pt]{amsart}

\usepackage{amsmath,amscd,amssymb,amsthm}
\usepackage{graphicx}
\usepackage{hyperref}
\usepackage{mathptmx}
\usepackage{esint}
\usepackage{pict2e}

\ifdefined\XeTeXversion
  \DeclareFontFamily{TU}{ptm}{}
  \DeclareFontShape{TU}{ptm}{m}{n}{<->ssub*lmr/m/n}{}
  \DeclareFontShape{TU}{ptm}{m}{it}{<->ssub*lmr/m/n}{}
  \DeclareFontShape{TU}{ptm}{m}{sc}{<->ssub*lmr/m/n}{}
  \DeclareFontShape{TU}{ptm}{m}{sl}{<->ssub*lmr/m/n}{}
  \DeclareFontShape{TU}{ptm}{b}{n}{<->ssub*lmr/m/n}{}
  \DeclareFontShape{TU}{ptm}{bx}{n}{<->ssub*lmr/m/n}{}
  \DeclareFontShape{TU}{ptm}{b}{it}{<->ssub*lmr/m/n}{}
  \DeclareFontShape{TU}{ptm}{bx}{it}{<->ssub*lmr/m/n}{}
\fi

\theoremstyle{plain}

\newtheorem{theorem}{Theorem}[section]
\newtheorem{lemma}[theorem]{Lemma}
\newtheorem{proposition}[theorem]{Proposition}
\newtheorem{corollary}[theorem]{Corollary}

\newtheorem{theoremx}{Theorem}

\DeclareMathOperator{\dev}{dev}
\DeclareMathOperator{\Deck}{Deck}
\DeclareMathOperator{\Conf}{Conf}
\allowdisplaybreaks[2]
\hypersetup{pdftitle={Compact conformally flat hypersurfaces in R4},
  pdfauthor={Mijia Lai and Yuntian Zhu}}

\hypersetup{hidelinks}
\begin{document}

\title[]{Compact conformally flat hypersurfaces in $\mathbb{R}^4$}
\author{Mijia Lai}
\address{School of Mathematical Sciences, Shanghai Jiao Tong University,\newline
Shanghai 200240, China}
\email{laimijia@sjtu.edu}

\author{Yuntian Zhu}
\address{School of Mathematical Sciences, Shanghai Jiao Tong University,\newline
Shanghai 200240, China}
\email{fxy012805@sjtu.edu.cn}

\date{}

\begin{abstract}
We prove that a closed hypersurface immersed in Euclidean
four-space is locally conformally flat if and only if it is
quasi-umbilical, thereby establishing a global counterpart
of the classical Cartan--Schouten theorem in dimension three.
As a consequence, we extend the classification theorems of
do Carmo, Dajczer and Mercuri and of Pinkall to this dimension.
In particular, every closed connected conformally flat
hypersurface in $\mathbb{R}^4$ is conformally equivalent to
either the standard three-sphere or a classical Schottky
manifold, allowing orientation-reversing generators in the
nonorientable case. We also determine all possible
diffeomorphism types and establish their realizability.
\end{abstract}

\maketitle

\section{Introduction}

Let $f:(M^n,g)\to\mathbb{R}^{n+1}$ be a conformal immersion of a
locally conformally flat Riemannian manifold of dimension $n\geq 4$.
It is a classical result of Cartan~\cite{Cartan} and, independently,
Schouten~\cite{Schouten} that $f$ has at most two distinct principal
curvatures at each point, one of which has multiplicity at least
$n-1$. Conversely, every hypersurface satisfying this condition is
locally conformally flat. Such hypersurfaces are called
\emph{quasi-umbilical}. This local characterization provides the
foundation for the global theory of compact conformally flat
hypersurfaces. In 1985, do Carmo, Dajczer and Mercuri~\cite{DDM}
determined their diffeomorphism types. In particular, they proved
that every closed, connected, orientable conformally flat
hypersurface of $\mathbb{R}^{n+1}$ is diffeomorphic to either
$\mathbb{S}^n$ or a connected sum of finitely many copies of
$\mathbb{S}^{n-1}\times\mathbb{S}^1$. Subsequently, in 1988,
Pinkall~\cite{Pinkall} obtained a finer classification in terms of
the induced conformal structure, showing that every such
hypersurface is conformally equivalent to either the standard
sphere or a classical Schottky manifold.

The three-dimensional classification problem was explicitly
left open by do Carmo, Dajczer and Mercuri~\cite[Remark~1.12]{DDM}.
The Cartan--Schouten theorem fails
locally in this dimension, as there exist conformally flat
hypersurfaces in $\mathbb{R}^4$ with three distinct principal
curvatures at every point. A simple example is provided by the
cone over the Clifford torus in $\mathbb{S}^3$, whose principal
curvatures are $-1/r$, $0$ and $1/r$, where $r$ denotes the
distance from the vertex. More generally, the local geometry of
conformally flat hypersurfaces with three distinct principal
curvatures is closely related to the theory of Guichard
nets~\cite{HertrichJeromin,Suyama}.

The essential distinction
between dimensions three and higher lies in the characterization
of local conformal flatness. While in dimensions $n\geq 4$ the
vanishing of the Weyl tensor imposes algebraic constraints on the
principal curvatures through the Gauss equation, in dimension three
the Weyl tensor vanishes identically, and local conformal flatness
is characterized by the vanishing of the Cotton tensor, which
imposes differential constraints on the second fundamental form.
It is therefore natural to ask whether compactness restores the
rigidity of the Cartan--Schouten theorem in dimension three.

The main purpose of this paper is to give an affirmative answer
to this question. We prove that the existence of even a single
point with three distinct principal curvatures is incompatible
with the compactness of a conformally flat hypersurface in
$\mathbb{R}^4$. More precisely, we establish the following global
counterpart of the Cartan--Schouten theorem.

\begin{theoremx}\label{thm:rigidity}
Let $f:M^3\to\mathbb{R}^4$ be a smooth immersion of a closed
three-dimensional manifold. Then the induced metric is locally
conformally flat if and only if $f$ is quasi-umbilical.
\end{theoremx}

In particular, every conformal immersion of the standard
three-sphere into $\mathbb{R}^4$ is quasi-umbilical.
As a consequence of Theorem~\ref{thm:rigidity}, we extend to dimension three the
global classification theorems of do Carmo, Dajczer and Mercuri
and of Pinkall.

\begin{theoremx}\label{thm:classification}
Let $f:M^3\to\mathbb R^4$ be a smooth immersion of a
closed, connected three-dimensional manifold whose
induced metric is locally conformally flat.
Set $k=b_1(M)$. Then the following assertions hold.

\begin{enumerate}
    \item If $M$ is orientable, then it is
    diffeomorphic to $\mathbb S^3$ when $k=0$
    and to
        $\mathop{\#}_{i=1}^{k}
        (\mathbb S^2\times\mathbb S^1)$
    when $k\geq1$.

    \item If $M$ is nonorientable, then $k\geq1$
    and $M$ is diffeomorphic to
    \[
        \left(
        \mathop{\#}_{i=1}^{k-1}
        (\mathbb S^2\times\mathbb S^1)
        \right)
        \#\,
        (\mathbb S^2\widetilde{\times}\mathbb S^1),
    \]
    where $\mathbb S^2\widetilde{\times}\mathbb S^1$
    denotes the nontrivial $\mathbb S^2$-bundle
    over $\mathbb S^1$. When $k=1$, only the
    nontrivial bundle occurs.

    \item With respect to its induced conformal
    structure, $M$ is conformally equivalent to
    the standard three-sphere when $k=0$ and to
    a classical Schottky manifold of rank $k$
    when $k\geq1$, allowing orientation-reversing
    generators in the nonorientable case.
\end{enumerate}

Conversely, every diffeomorphism type listed above
admits a conformally flat immersion into $\mathbb R^4$,
and every orientable type admits a conformally flat
embedding.
\end{theoremx}

The proof of Theorem~\ref{thm:rigidity} starts on the open set
$\mathcal G$ where $\kappa_1<\kappa_2<\kappa_3$. There we
put $m=\kappa_2$ and $s=\sqrt{(\kappa_2-\kappa_1)(\kappa_3-\kappa_2)}$.
If $K_{ij}$ denotes the sectional curvature of the principal plane
spanned by $e_i$ and $e_j$, the Gauss equation gives
\[
   K_{12}+K_{23}-K_{13}=m^2+s^2.
\]
Let $B_{ij}$ be the projection of $\nabla_{e_i}e_i+\nabla_{e_j}e_j$
onto this plane, where the $e_i$ form a local orthonormal principal frame.
The Codazzi equations for the shape operator and the Schouten
tensor give local principal coordinates in which we can compute
the divergence of $Z_0=s^2(B_{12}+B_{23}-B_{13})$.
Writing $\phi=\arctan((\kappa_3-m)/s)$, we can isolate the terms
of indefinite sign in a single inner product
$-\langle W,\nabla\phi\rangle$, where
$W=s((\kappa_3-m)B_{12}-(m-\kappa_1)B_{23})$.
The product rule then suggests adding $(\phi-\pi/4)W$ to $Z_0$.
This cancels the inner product and gives a vector field $Z$ satisfying
\[
   \operatorname{div}Z\geq (1-\pi/4)s^2(m^2+s^2)
   \qquad\text{on }\mathcal G.
\]
Although $Z$ need not extend smoothly across $\{s=0\}$, a one-sided
bound for $\langle Z,\nabla s\rangle$ controls the error introduced by
a cutoff in $s$. Integration then gives $\int_M s^4\,dV_g=0$, without
any regularity assumption on $\partial\mathcal G$.

For Theorem~\ref{thm:classification}, we use Reckziegel's
theorem~\cite{Reckziegel} to prove that the leaves of the double
principal distribution on the nonumbilic locus are complete.
Total umbilicity and boundedness of $f(M)$ then show that each
leaf is an embedded two-sphere with round image.
Following the height function argument of do Carmo, Dajczer and
Mercuri~\cite[\S5]{DDM}, we cut along the leaves containing saddle
points of a Morse height function. Morse theory for manifolds with
boundary shows that every resulting piece is simply connected.
Regluing along a spanning tree of the dual graph gives a connected,
simply connected manifold $X$. The Mayer--Vietoris sequence shows
that $X$ has $b_1(M)$ pairs of boundary spheres. We lift the natural
map $X\to M$ to the universal cover of $M$ and compose the lift with
the developing map. Capping the boundary components of $X$ with
abstract copies of round balls extends this composition to a covering
of $\mathbb S^3$, hence to a homeomorphism. If $b_1(M)=0$, this
already identifies $M$ conformally with $\mathbb S^3$. Otherwise,
the M\"obius transformations realizing the original boundary pairings
generate the holonomy group, a classical Schottky group of rank
$b_1(M)$. The same pairings determine the connected sum decomposition
of $M$.

The paper is organized as follows. In Section~\ref{sec:rigidity} we
prove Theorem~\ref{thm:rigidity} by deriving the divergence identity
and the estimate needed for the cutoff argument.
Section~\ref{sec:global-geometry} describes the principal foliation
on the nonumbilic locus and its local product structure.
In Section~\ref{sec:classification} we construct the cut manifold,
identify its conformal image and use the sphere pairings to prove
the classification in Theorem~\ref{thm:classification}.
Finally, in Section~\ref{sec:realization} we prove the converse by
constructing immersions of all the listed manifolds and embeddings
of the orientable ones.

\section{Proof of Theorem A}
\label{sec:rigidity}

Let $f:M^3\to\mathbb{R}^4$ be a smooth immersion of a closed
three-manifold. We write $g$ for the induced metric, $\nabla$ for
its Levi-Civita connection, and $S$ for the shape operator with
respect to a local unit normal $N$, with $dN=-df\circ S$. We
identify symmetric two-tensors with self-adjoint endomorphisms
using $g$.

\subsection{The Codazzi equations and Guichard nets}
\label{subsec:guichard}

With the convention $R(X,Y)=[\nabla_X,\nabla_Y]-\nabla_{[X,Y]}$,
the Gauss and Codazzi equations are
\begin{align}
    R(X,Y)Z&=\langle SY,Z\rangle SX-\langle SX,Z\rangle SY,
    \label{eq:gauss}\\
    (\nabla_X S)Y&=(\nabla_Y S)X.
    \label{eq:codazzi-S}
\end{align}
Contracting \eqref{eq:gauss} gives
$\operatorname{Ric}=(\operatorname{tr}S)S-S^2$ and
$\operatorname{Scal}=2\sigma_2(S)$, where $\sigma_2(S)$ is the
second elementary symmetric function of the principal curvatures.
Thus the Schouten tensor is
\begin{equation}
\label{eq:schouten}
    P=\operatorname{Ric}-\tfrac14\operatorname{Scal}\,I
    =(\operatorname{tr}S)S-S^2-\tfrac12\sigma_2(S)I.
\end{equation}
In dimension three, local conformal flatness is equivalent to the
vanishing of the Cotton tensor, that is, to the Codazzi equation
\begin{equation}
\label{eq:codazzi-P}
    (\nabla_X P)Y=(\nabla_Y P)X.
\end{equation}

\begin{lemma}
\label{lem:quasi-implies-flat}
Every quasi-umbilical hypersurface in $\mathbb{R}^4$ is locally
conformally flat.
\end{lemma}

\begin{proof}
Off the umbilic set $\mathcal{U}$, let $\lambda$ and $\mu$ be
the double and simple principal curvatures, respectively.
By \eqref{eq:schouten}, $P=\lambda S-\tfrac12\lambda^2 I$.
For orthonormal local sections $X,Y$ of $E_\lambda=\ker(S-\lambda I)$,
we have $X(\lambda)=\langle(\nabla_X S)Y,Y\rangle
=\langle(\nabla_Y S)X,Y\rangle=0$ by \eqref{eq:codazzi-S}. Thus
\begin{equation}
\label{eq:lambda-constant}
    X(\lambda)=0\qquad\text{for every }X\in E_\lambda.
\end{equation}
For arbitrary tangent fields $X,Y$, differentiation of $P$ and
\eqref{eq:codazzi-S} give
\[
    (\nabla_X P)Y-(\nabla_Y P)X
    =X(\lambda)(S-\lambda I)Y-Y(\lambda)(S-\lambda I)X.
\]
The right-hand side is alternating in $X,Y$ and vanishes
if either argument belongs to $E_\lambda$. Since $E_\lambda$
has codimension one, it vanishes identically.
On $\operatorname{int}\mathcal{U}$, the Codazzi equation for
$S=\lambda I$ gives $d\lambda=0$. Hence the Cotton tensor
vanishes everywhere by continuity.
\end{proof}

For the converse, assume that $g$ is locally conformally flat.
The assertion is unchanged under reversal of the unit normal.
We may therefore pass to the compact normal double cover if
necessary and fix a global unit normal. Let
$\kappa_1\leq\kappa_2\leq\kappa_3$ be the ordered principal
curvatures. By Singley~\cite{Singley}, the functions $\kappa_i$
are continuous on $M$ and smooth on the open set
\[
    \mathcal G=\{p\in M:\kappa_1(p)<\kappa_2(p)<\kappa_3(p)\}.
\]
Put
\[
    m=\kappa_2,\quad x=m-\kappa_1,\quad y=\kappa_3-m,
    \quad L=x+y,\quad s=\sqrt{xy}.
\]
These functions are continuous on $M$ and smooth on
$\mathcal G=\{s>0\}$. It therefore suffices to prove
that $s\equiv0$.

These functions are continuous on $M$ and smooth on
$\mathcal G=\{s>0\}$. It therefore suffices to prove
that $s\equiv0$.

To this end, we first examine the geometric consequences
of the two Codazzi equations on $\mathcal G$.
Choose a local orthonormal principal frame $e_1,e_2,e_3$
with dual coframe $\omega_1,\omega_2,\omega_3$.
By \eqref{eq:schouten}, this frame also diagonalizes $P$.
We shall use \eqref{eq:codazzi-S} and \eqref{eq:codazzi-P}
to find integrating factors for the one-forms $\omega_i$.
The resulting local principal coordinates satisfy
the Guichard condition.

\begin{lemma}
\label{lem:closed-forms}
For $\{i,j,k\}=\{1,2,3\}$, put
$r_i=\sqrt{|(\kappa_i-\kappa_j)(\kappa_i-\kappa_k)|}$.
Then the one-forms $r_i\omega_i$ are closed. Moreover,
\begin{equation}
\label{eq:log-ri}
    e_j(\log r_i)
    =\frac{e_j(\kappa_i)}{\kappa_i-\kappa_j}
    =-\langle\nabla_{e_i}e_j,e_i\rangle
    \qquad (i\neq j).
\end{equation}
\end{lemma}

\begin{proof}
By \eqref{eq:schouten}, we have $Pe_i=p_i e_i$, where, for
pairwise distinct $i,j,k$,
\begin{equation}
\label{eq:principal-algebra}
    p_i-p_j=(\kappa_i-\kappa_j)\kappa_k,\qquad
    \kappa_i^2-2p_i=(\kappa_i-\kappa_j)(\kappa_i-\kappa_k).
\end{equation}
Taking the $e_k$-component of \eqref{eq:codazzi-S} gives
\[
    (\kappa_j-\kappa_k)\langle\nabla_{e_i}e_j,e_k\rangle
    =(\kappa_i-\kappa_k)\langle\nabla_{e_j}e_i,e_k\rangle.
\]
By \eqref{eq:principal-algebra}, the corresponding equation for
$P$ multiplies the two sides by $\kappa_i$ and $\kappa_j$,
respectively. Since $\kappa_i\neq\kappa_j$, both sides vanish.
Thus
\begin{equation}
\label{eq:mixed-connection}
    \langle\nabla_{e_i}e_j,e_k\rangle=0
    \qquad\text{for pairwise distinct }i,j,k .
\end{equation}

The two Codazzi equations with a repeated index give
$e_j(\kappa_i)=(\kappa_j-\kappa_i)
\langle\nabla_{e_i}e_j,e_i\rangle$ and
$e_j(p_i)=\kappa_k e_j(\kappa_i)$. Consequently,
\[
    e_j(\log r_i)
    =\frac{\kappa_i e_j(\kappa_i)-e_j(p_i)}{\kappa_i^2-2p_i}
    =\frac{e_j(\kappa_i)}{\kappa_i-\kappa_j},
\]
which proves \eqref{eq:log-ri}. By \eqref{eq:mixed-connection},
$[e_j,e_k]$ has no $e_i$-component, so
$d(r_i\omega_i)(e_j,e_k)=0$. For the remaining components,
\eqref{eq:log-ri} gives
\[
    d(r_i\omega_i)(e_j,e_i)
    =e_j(r_i)+r_i\langle\nabla_{e_i}e_j,e_i\rangle=0.
    \qedhere
\]
\end{proof}

Since the closed forms $r_i\omega_i$ are pointwise independent,
their local primitives $u_i$, with $du_i=r_i\omega_i$, form a coordinate system. On each
connected overlap the corresponding coordinates differ only by
signs and additive constants, since the ordered principal lines
are fixed. Define $\phi\in(0,\pi/2)$ by
$a=\sin\phi=\sqrt{y/L}$ and $b=\cos\phi=\sqrt{x/L}$.
Put $w=ab$, so that $s=Lw$, $x=sb/a$ and $y=sa/b$. Since
$(r_1,r_2,r_3)=(Lb,s,La)$, we obtain
\begin{equation}
\label{eq:guichard-metric}
    g=\frac{1}{s^2}\big(a^2\,du_1^2+du_2^2+b^2\,du_3^2\big).
\end{equation}
Thus the Lam\'e coefficients $(h_1,h_2,h_3)=s^{-1}(a,1,b)$
satisfy the Guichard condition $h_1^2+h_3^2=h_2^2$.
In particular, applying \eqref{eq:log-ri} with $i=2$ gives
\begin{equation}
\label{eq:directional-s}
    e_1(s)=\frac{a}{b}e_1(m),\qquad
    e_3(s)=-\frac{b}{a}e_3(m).
\end{equation}

\subsection{A divergence identity on the generic locus}
\label{subsec:divergence}

For $i\neq j$, write $K_{ij}=\langle R(e_i,e_j)e_j,e_i\rangle$.
By the Gauss equation,
\begin{equation}
\label{eq:middle-curvature}
    K_{12}+K_{23}-K_{13}
    =(m-x)m+m(m+y)-(m-x)(m+y)=m^2+s^2.
\end{equation}
To express the left-hand side in divergence form, set
\begin{equation}
\label{eq:plane-fields}
    \gamma_{ij}=\langle\nabla_{e_i}e_i,e_j\rangle,\qquad
    B_{ij}=\gamma_{ji}e_i+\gamma_{ij}e_j .
\end{equation}
In other words, $B_{ij}$ is the projection of
$\nabla_{e_i}e_i+\nabla_{e_j}e_j$ onto the $(i,j)$-plane.
Under a change of principal frame $e_\ell\mapsto
\varepsilon_\ell e_\ell$, the signs $\varepsilon_\ell$ are
locally constant and $\gamma_{ij}$ changes to
$\varepsilon_j\gamma_{ij}$. Hence each $B_{ij}$ is smooth
and globally defined on $\mathcal G$, even when the principal
lines are nonorientable.

For distinct $i,j,k$, metric compatibility and
\eqref{eq:mixed-connection} give
\[
\begin{aligned}
    \nabla_{e_i}e_j&=-\gamma_{ij}e_i,
    &\operatorname{div}e_i&=-\gamma_{ji}-\gamma_{ki},\\
    [e_i,e_j]&=-\gamma_{ij}e_i+\gamma_{ji}e_j .
\end{aligned}
\]
In the $e_i$-component of $R(e_i,e_j)e_j$, the bracket
contributes $-\gamma_{ij}^2-\gamma_{ji}^2$. Combining all
three terms gives
\[
    K_{ij}=e_i(\gamma_{ji})+e_j(\gamma_{ij})
         -\gamma_{ji}^2-\gamma_{ij}^2-\gamma_{ik}\gamma_{jk}.
\]
Comparing this with the divergence of \eqref{eq:plane-fields},
we obtain
\begin{equation}
\label{eq:plane-div}
    \operatorname{div}B_{ij}
    =K_{ij}+\gamma_{ik}\gamma_{jk}
       -\gamma_{ji}\gamma_{ki}-\gamma_{ij}\gamma_{kj}.
\end{equation}

The curvature terms in \eqref{eq:plane-div} combine as in
\eqref{eq:middle-curvature} for the field
\[
    Z_0=s^2(B_{12}+B_{23}-B_{13}).
\]
To express the mixed terms in its divergence, put
\[
    \rho=\tan\phi=\frac{y}{s}=\frac{s}{x},\qquad
    \tau=\rho-\rho^{-1},\qquad \delta=\phi-\frac{\pi}{4}.
\]

\begin{proposition}
\label{prop:divergence}
Let
\begin{equation}
\label{eq:vector-Z}
    W=s(yB_{12}-xB_{23}),\qquad Z=Z_0+\delta W.
\end{equation}
Then, with $Q=m^2+|\nabla\log s|^2+e_2(\phi)^2$, we have
\begin{equation}
\label{eq:main-divergence}
    \operatorname{div}Z
    =s^2\big((1+\delta\tau)Q-2\delta sm+s^2\big).
\end{equation}
In particular,
\begin{equation}
\label{eq:positive-divergence}
    \operatorname{div}Z\geq
    \left(1-\frac{\pi}{4}\right)s^2(m^2+s^2)>0
    \qquad\text{on }\mathcal G.
\end{equation}
\end{proposition}

\begin{proof}
Put $T_i=e_i(\log s)$ and $P_i=e_i(\phi)$.
By \eqref{eq:log-ri}, we have $\gamma_{ij}=e_j(\log r_i)$.
Substituting $(r_1,r_2,r_3)=(s/a,s,s/b)$ gives
\begin{equation}
\label{eq:principal-coefficients}
\begin{aligned}
    \gamma_{21}&=T_1,               &\gamma_{31}&=T_1+\rho P_1,\\
    \gamma_{12}&=T_2-\rho^{-1}P_2,  &\gamma_{32}&=T_2+\rho P_2,\\
    \gamma_{13}&=T_3-\rho^{-1}P_3,  &\gamma_{23}&=T_3 .
\end{aligned}
\end{equation}
For symmetric weights $q_{ij}=q_{ji}$ depending on $\phi$,
the product rule and \eqref{eq:plane-div} give
\begin{equation}
\label{eq:weighted-gauss}
    s^{-2}\operatorname{div}\left(s^2\sum_{i<j}q_{ij}B_{ij}\right)
    =\sum_{i<j}q_{ij}K_{ij}+\sum_i E_i.
\end{equation}
Here $E_i$ collects the derivatives in the $e_i$-direction.
For $\{i,j,k\}=\{1,2,3\}$, the three fields $B_{jk}$, $B_{ij}$
and $B_{ik}$ contribute $q_{jk}$, $-q_{ij}$ and $-q_{ik}$,
respectively, to the coefficient of $\gamma_{ji}\gamma_{ki}$.
Including the derivatives of the weights, we obtain
\begin{equation}
\label{eq:directional-errors}
\begin{aligned}
    E_i={}&(q_{jk}-q_{ij}-q_{ik})\gamma_{ji}\gamma_{ki}\\
      &+(2q_{ij}T_i+q'_{ij}P_i)\gamma_{ji}
       +(2q_{ik}T_i+q'_{ik}P_i)\gamma_{ki},
\end{aligned}
\end{equation}
where the prime denotes differentiation with respect to $\phi$.

For $Z_0$ the weights are $q_{12}=q_{23}=1$ and $q_{13}=-1$.
Substitution of \eqref{eq:principal-coefficients} into
\eqref{eq:directional-errors} gives
\[
\begin{aligned}
    E_1&=T_1^2-\rho T_1P_1,\\
    E_2&=T_2^2-\tau T_2P_2+3P_2^2,\\
    E_3&=T_3^2+\rho^{-1}T_3P_3 .
\end{aligned}
\]
Subtracting $|\nabla\log s|^2+P_2^2$ from $E_1+E_2+E_3$
leaves
\[
    -\rho T_1P_1-(\tau T_2-2P_2)P_2+\rho^{-1}T_3P_3.
\]
This expression is $-s^{-2}\langle W,\nabla\phi\rangle$.
Indeed, by \eqref{eq:plane-fields} and
\eqref{eq:principal-coefficients},
\begin{equation}
\label{eq:W-components}
\begin{aligned}
    s^{-2}W&=\rho B_{12}-\rho^{-1}B_{23}\\
       &=\rho T_1e_1+(\tau T_2-2P_2)e_2-\rho^{-1}T_3e_3.
\end{aligned}
\end{equation}
Thus \eqref{eq:middle-curvature} and \eqref{eq:weighted-gauss}
give
\begin{equation}
\label{eq:base-div}
    \operatorname{div}Z_0=s^2(Q+s^2)-\langle W,\nabla\phi\rangle.
\end{equation}

Since $\nabla\delta=\nabla\phi$, the product rule gives
$\operatorname{div}(\delta W)=\langle W,\nabla\phi\rangle
+\delta\operatorname{div}W$. The inner product cancels the
last term in \eqref{eq:base-div}. For $W$ the weights in
\eqref{eq:weighted-gauss} are $q_{12}=\rho$,
$q_{23}=-\rho^{-1}$ and $q_{13}=0$, so the curvature term is
\[
    \rho K_{12}-\rho^{-1}K_{23}
    =\tau m^2-(\rho x+\rho^{-1}y)m=\tau m^2-2sm.
\]
Using $\rho'=1+\rho^2$ and $(-\rho^{-1})'=1+\rho^{-2}$ in
\eqref{eq:directional-errors}, we find
\[
    E_1=\tau T_1^2,\qquad E_2=\tau(T_2^2+P_2^2),\qquad E_3=\tau T_3^2.
\]
For instance, the coefficient of $T_2P_2$ vanishes since
$\rho^2+\rho^{-2}-2-\tau^2=0$. Hence
\begin{equation}
\label{eq:W-div}
    \operatorname{div}W=s^2(\tau Q-2sm).
\end{equation}

Combining \eqref{eq:base-div} and \eqref{eq:W-div} now gives
\eqref{eq:main-divergence}. The cancellation holds for any
constant subtracted from $\phi$. The choice $\pi/4$ ensures
that $\delta$ and $\tau$ have the same sign, since $\tan\phi$
is increasing and $\tan(\pi/4)=1$. Thus $\delta\tau\geq0$,
and \eqref{eq:positive-divergence} follows from $Q\geq m^2$,
$2|sm|\leq m^2+s^2$ and $|\delta|<\pi/4$.
\end{proof}

\subsection{A one-sided estimate and the cutoff argument}
\label{subsec:degenerate}

Proposition~\ref{prop:divergence} shows that
$\operatorname{div}Z>0$ on $\mathcal G$.
However, since $Z$ need not extend smoothly across
$\{s=0\}$, we cannot apply the divergence theorem
directly on $M$.

To overcome this difficulty, we introduce a nondecreasing
cutoff depending on $s$ and vanishing near $\{s=0\}$.
By the product rule, the resulting error term involves
$\langle Z,\nabla s\rangle$, for which a lower bound
will suffice.

\begin{lemma}
\label{lem:flux-estimate}
There is a universal constant $C>0$ such that
\begin{equation}
\label{eq:flux-estimate}
    \langle Z,\nabla s\rangle\geq-Cs|\nabla S|^2
    \qquad\text{on }\mathcal G.
\end{equation}
\end{lemma}

\begin{proof}
Reversing the normal interchanges $x,y$ and $B_{12},B_{23}$,
fixes $B_{13}$ and $s$, and replaces $\phi$ by $\pi/2-\phi$.
Thus both $\delta$ and $W$ change sign, while $Z$ is unchanged.
We may therefore assume at the point in question that $y\leq x$.
Then $0<\rho\leq1$, $\tau\leq0$, $\delta\leq0$ and
$w=\rho/(1+\rho^2)\leq\rho$.

Since $X(\kappa_i)=\langle(\nabla_XS)e_i,e_i\rangle$,
we have $|\nabla\kappa_i|\leq|\nabla S|$.
Differentiating $s^2=xy$ and $s=\rho x$ gives
\begin{equation}
\label{eq:basic-gradient}
    2\rho\nabla s=\rho^2\nabla x+\nabla y,\qquad
    s\nabla\phi=w(\nabla s-\rho\nabla x).
\end{equation}
In particular, $\rho|\nabla s|+|\nabla x|\leq C|\nabla S|$.

Recall that $T_i=e_i(\log s)$ and $P_i=e_i(\phi)$.
By \eqref{eq:principal-coefficients} and \eqref{eq:W-components},
\[
\begin{aligned}
    s^{-2}Z={}&\rho(\delta T_1-P_1)e_1
       +\big((2+\delta\tau)T_2+(\tau-2\delta)P_2\big)e_2\\
       &+\rho^{-1}(P_3-\delta T_3)e_3 .
\end{aligned}
\]
Write $v_i=e_i(s)$ and $\xi_i=e_i(x)$. Substituting
$sT_i=v_i$ and $sP_i=w(v_i-\rho\xi_i)$ yields
\begin{equation}
\label{eq:flux-decomposition}
\begin{aligned}
    s^{-1}\langle Z,\nabla s\rangle
      ={}&\rho(\delta-w)v_1^2+\rho^{-1}(w-\delta)v_3^2\\
         &+\big(2+\tau w+\delta(\tau-2w)\big)v_2^2+\mathcal R,
\end{aligned}
\end{equation}
where
\[
    \mathcal R=w\big(\rho^2v_1\xi_1
           -\rho(\tau-2\delta)v_2\xi_2-v_3\xi_3\big).
\]
Since $\rho\tau=\rho^2-1$, the coefficients inside the
parentheses are bounded. Hence \eqref{eq:basic-gradient} gives
\[
    |\mathcal R|\leq Cw|\nabla s|\,|\nabla x|
       \leq C|\nabla S|^2.
\]
The coefficient of $v_3^2$ is positive, and
\[
    2+\tau w+\delta(\tau-2w)
    \geq 2+\frac{\rho^2-1}{1+\rho^2}\geq1.
\]
Only the coefficient of $v_1^2$ in \eqref{eq:flux-decomposition}
is negative. By \eqref{eq:directional-s},
$v_1=\rho e_1(m)$, so
\[
    \rho(w-\delta)v_1^2
    =(w-\delta)\rho^3|e_1(m)|^2\leq C|\nabla S|^2.
\]
Multiplying by $s$ proves \eqref{eq:flux-estimate}.
\end{proof}

We are now ready to complete the proof of Theorem~\ref{thm:rigidity}.

\begin{proof}[Proof of Theorem~\ref{thm:rigidity}]
The sufficiency follows from Lemma~\ref{lem:quasi-implies-flat}.
For the converse, choose a smooth nondecreasing function
$\eta:[0,\infty)\to[0,1]$ equal to zero on $[0,1]$ and to one
on $[2,\infty)$. Put $\eta_\varepsilon=\eta(s/\varepsilon)$
and $V_\varepsilon=\{\varepsilon<s<2\varepsilon\}$.

Since $s$ is continuous on $M$ and smooth on $\mathcal{G}$,
the field $\eta_\varepsilon Z$ extends smoothly by zero across
$M\setminus\mathcal{G}$. Applying the divergence theorem on $M$
and using \eqref{eq:positive-divergence} and \eqref{eq:flux-estimate},
we obtain
\begin{equation}
\label{eq:cutoff-bound}
\begin{aligned}
    \left(1-\frac{\pi}{4}\right)
    \int_M\eta_\varepsilon s^4\,dV_g
    &\leq\int_{\mathcal{G}}\eta_\varepsilon
             \operatorname{div}Z\,dV_g\\
    &=-\frac{1}{\varepsilon}\int_{V_\varepsilon}
       \eta'(s/\varepsilon)\langle Z,\nabla s\rangle\,dV_g\\
    &\leq C\int_{V_\varepsilon}|\nabla S|^2\,dV_g.
\end{aligned}
\end{equation}
The last inequality follows from $0\leq\eta'\leq\|\eta'\|_\infty$
and $s/\varepsilon\leq2$ on $V_\varepsilon$.

The characteristic functions of $V_\varepsilon$ converge
pointwise to zero, while $\eta_\varepsilon s^4\to s^4$
everywhere on $M$. Since $M$ is compact, both $|\nabla S|^2$
and $s^4$ are integrable. Dominated convergence in
\eqref{eq:cutoff-bound} gives $\int_M s^4\,dV_g=0$.
By continuity, $s\equiv0$. Thus $\mathcal{G}=\varnothing$,
and $f$ is quasi-umbilical everywhere.
\end{proof}

\section{The global geometry of quasi-umbilical hypersurfaces}
\label{sec:global-geometry}

Let $f:M^3\to\mathbb R^4$ be a smooth quasi-umbilical
immersion of a closed connected three-manifold.
Write $\mathcal U$ for the umbilic set and
$\mathcal V=M\setminus\mathcal U$.
In this section, we show that $\mathcal V$ is foliated
by embedded two-spheres, each mapped diffeomorphically
onto a round two-sphere by $f$. We then study the local
product structure of this foliation and determine the
diffeomorphism type of each connected component of
$\mathcal V$. We allow $M$ to be nonorientable.

With respect to a local unit normal $N$, let $\lambda$ denote
the principal curvature of multiplicity at least two and put
$\mu=\operatorname{tr}S-2\lambda$.

On $\mathcal V$, the principal curvatures $\lambda$ and $\mu$
have constant multiplicities two and one, respectively.
Hence both principal curvatures and their corresponding
principal distributions are smooth locally
by Reckziegel~\cite{Reckziegel} (see also \cite[Theorem~3.4(1),(2)]{Funar}).

The distribution $E_\lambda=\ker(S-\lambda I)$ is independent
of the choice of the unit normal $N$.
Put $b=\mu-\lambda$ and let $T$ be a local unit section of
the simple principal line. Reversing $N$ changes the signs of all three functions, so
$|b|$ is globally defined and $\mathcal{U}=\{|b|=0\}$. And $E_\lambda=T^\perp$ and
$S=\lambda I+bT\otimes T^\flat$.

\begin{lemma}
\label{lem:principal-foliation}
The distribution $E_\lambda$ is integrable and its leaves
are totally umbilical in $M$. Moreover, the locally defined
one-form $bT^\flat$ is closed.
\end{lemma}

\begin{proof}
For $X\in E_\lambda$, we have $X(\lambda)=0$ by
\eqref{eq:lambda-constant}. Comparing the two components of
$(\nabla_X S)T=(\nabla_T S)X$ gives
\begin{equation}
\label{eq:principal-codazzi}
    \nabla_XT=\frac{T(\lambda)}{b}X,\qquad
    X(b)=b\langle X,\nabla_TT\rangle .
\end{equation}
Consequently, for $X,Y\in E_\lambda$,
\[
    \langle\nabla_XY,T\rangle
       =-\frac{T(\lambda)}{b}\langle X,Y\rangle.
\]
Symmetry gives $[X,Y]\in E_\lambda$, and the same identity
shows that the leaves are totally umbilical. Now put
$\alpha=bT^\flat$. Then $d\alpha(X,Y)=-\alpha([X,Y])=0$ and
$d\alpha(T,X)=-X(b)+b\langle X,\nabla_TT\rangle=0$.
\end{proof}

Let $\mathcal F$ denote the resulting foliation of $\mathcal V$.
By a leaf we mean a maximal connected leaf. Although
$\mathcal V$ need not be closed in $M$, the completeness
theorem of Reckziegel applies on $\mathcal V$, as in the
higher-dimensional case \cite[Lemma~2.2]{DDM}.

\begin{proposition}
\label{prop:spherical-leaves}
Each leaf $L$ of $\mathcal F$ is an embedded two-sided
two-sphere in $M$, and $f|_L$ maps $L$ diffeomorphically onto
a round two-sphere in $\mathbb R^4$.
\end{proposition}

\begin{proof}
Suppose $\mathcal V\neq\varnothing$. In the notation of
Reckziegel~\cite{Reckziegel}, the repeated principal curvature
defines a section $\Lambda$ of the dual normal bundle by
\[
    \Lambda(\eta)=\lambda\langle N,\eta\rangle .
\]
Changing $N$ to $-N$ changes $\lambda$ to $-\lambda$, so this
section is globally defined. It is continuous on $M$ since
$\lambda$ is locally the middle eigenvalue of $S$. Its
multiplicity is two on $\mathcal V$ and three on $\mathcal U$.
Thus $\mathcal V$ is precisely the set of minimum multiplicity.
Since $N$ is parallel in the normal bundle, for $X\in E_\lambda$
we have
\[
    (\nabla_X^\perp\Lambda)(\eta)
       =X(\lambda)\langle N,\eta\rangle=0.
\]
Thus $\Lambda$ is parallel along the leaves. Since $M$ is complete
and the minimum multiplicity is two, Reckziegel's completeness
theorem~\cite{Reckziegel} implies that each leaf is complete in
its induced metric (see also \cite[Theorem~3.4(5)]{Funar}).

By \eqref{eq:principal-codazzi}, the second fundamental form
of $f|_L$ in $\mathbb R^4$ is $g|_L\,H$, where locally
\[
    H=\lambda N-\frac{T(\lambda)}{b}\,df(T).
\]
The Codazzi equation for $f|_L$ gives
$\langle Y,Z\rangle\nabla_X^\perp H
=\langle X,Z\rangle\nabla_Y^\perp H$ for $X,Y,Z\in TL$.
Taking $Y=Z$ unit and orthogonal to $X$ shows that $H$ is
parallel in the normal bundle of the surface. In particular, $|H|$
is constant. Moreover, the Weingarten formula gives
\[
 D_XH=-df(A_HX)+\nabla_X^\perp H=-|H|^2df(X).
\]
If $H=0$, the Gauss formula gives
$D_Xdf(Y)=df(\nabla_X^L Y)$, so $df(TL)$ is parallel for the
Euclidean connection and is a fixed two-dimensional subspace.
Thus $f(L)$ lies in an affine plane.

Suppose now that $H\ne0$. Since $|H|$ is constant, we have
\[
 D_X\left(f+\frac{H}{|H|^2}\right)=0.
\]
Hence $c=f+H/|H|^2$ is constant. The Gauss formula and the
expression for $D_XH$ show that $df(TL)\oplus\mathbb R H$ is
parallel for the Euclidean connection and coincides with a fixed
three-dimensional subspace $E\subset\mathbb R^4$. Since
\[
 f-c=-\frac{H}{|H|^2}\in E,\qquad |f-c|=\frac1{|H|},
\]
the image lies in a round two-sphere of radius $1/|H|$ centered
at $c$ in the affine space $c+E$.

Denote the resulting plane or sphere by $\Sigma$.
Then $f|_L:L\to\Sigma$ is a local isometry from a complete
connected surface, hence a covering. Since $\Sigma$ is simply
connected, this is an isometry onto $\Sigma$. The plane is
excluded because $f(M)$ is bounded.

In particular, $L$ is compact. Its inclusion into $M$ is
therefore an embedding, and its normal line bundle in $M$ is
trivial since $L$ is simply connected.
\end{proof}

Having described the geometry of individual leaves,
we now examine the local structure of the foliation
$\mathcal F$ near a given leaf.

\begin{lemma}
\label{lem:round-family}
Every leaf $L$ admits arbitrarily small saturated product
neighborhoods with coordinates
$(t,\omega)\in(-\varepsilon,\varepsilon)\times\mathbb S^2$
such that $L=\{t=0\}$ and each slice
$L_t=\{t\}\times\mathbb S^2$ is a leaf of $\mathcal F$.
In these coordinates, the immersion takes the form
\begin{equation}
\label{eq:round-family}
    f(t,\omega)=c(t)+r(t)E(t)\omega,
\end{equation}
where $c(t)\in\mathbb R^4$, $r(t)>0$, and
$E(t):\mathbb R^3\to\mathbb R^4$ is a linear isometry
onto its image. All three data depend smoothly on $t$.
\end{lemma}

\begin{proof}
By Proposition~\ref{prop:spherical-leaves}, $L$ has a simply
connected tubular neighborhood $U\subset\mathcal V$. Both $N$
and $T$ may be chosen smoothly on $U$. By
Lemma~\ref{lem:principal-foliation}, there exists a function $u$
on $U$ with
\[
    du=bT^\flat,\qquad u|_L=0.
\]
Compactness of $L$ gives a common interval of definition for
the flow $\Phi_t$ of $W=T/b$ starting on $L$. Since
$\frac{d}{dt}u(\Phi_t(p))=du_{\Phi_t(p)}(W)=1$, we have
$u(\Phi_t(p))=t$ for every $p\in L$. Together with uniqueness of
the flow this implies that the map
\[
 F:(-\varepsilon,\varepsilon)\times L\longrightarrow U,\qquad
 F(t,p)=\Phi_t(p),
\]
is injective. Its differential sends $(a,X)$ to
$aW_{\Phi_t(p)}+(d\Phi_t)_pX$. Applying $du$ gives $a$,
and $(d\Phi_t)_p$ is injective. Thus $F$ identifies the product
with an open neighborhood of $L$. Each slice is tangent to
$\ker du=E_\lambda$, so it is open in the leaf containing it.
It is also closed there by compactness and hence is the entire leaf.

By Proposition~\ref{prop:spherical-leaves}, the mean curvature
vector $H=\lambda N-(T(\lambda)/b)\,df(T)$ of the leaves in
$\mathbb R^4$ is smooth and nowhere zero on this neighborhood.
Fix $p_0\in L$ and put $p(t)=\Phi_t(p_0)$. The center, radius
and linear space parallel to the affine span of $f(L_t)$ are
\[
 \begin{aligned}
 c(t)&=f(p(t))+\frac{H(p(t))}{|H(p(t))|^2},&
 r(t)&=\frac{1}{|H(p(t))|},\\
 P(t)&=df_{p(t)}(E_\lambda(p(t)))\oplus\mathbb R H(p(t)).
 \end{aligned}
\]
In particular, $c(t)$, $r(t)$ and $P(t)$ depend smoothly on $t$.

Choose a smooth orthonormal frame of $P(t)$ and denote by
$E(t):\mathbb R^3\to\mathbb R^4$ the associated linear isometry
onto $P(t)$. On each slice $L_t$ the map
\[
 p\longmapsto r(t)^{-1}E(t)^*(f(p)-c(t))
\]
is a diffeomorphism onto $\mathbb S^2$ by
Proposition~\ref{prop:spherical-leaves}. Together with $t=u$,
these smoothly varying diffeomorphisms give the required coordinates.
\end{proof}

We now turn from the local description of the foliation
in Lemma~\ref{lem:round-family} to the global structure
of the connected components of $\mathcal V$.

\begin{corollary}
\label{prop:nonumbilic-components}
Each connected component $V$ of $\mathcal V$ is diffeomorphic
to $\mathbb S^2\times I$ for an open interval $I$, with leaves
given by the slices, unless $V=M$ and the foliation is a
trivial $\mathbb S^2$-bundle over $\mathbb S^1$.
\end{corollary}

\begin{proof}
Distinct leaves are disjoint compact sets and hence admit
disjoint saturated neighborhoods by Lemma~\ref{lem:round-family}.
Thus $V/\mathcal F$ is Hausdorff. The local products give an
open quotient map, so the quotient is second countable.
On connected overlaps the one-forms $bT^\flat$ agree up to
sign. Thus the transverse coordinates satisfy
$\widetilde u=\pm u+c$ for a constant $c$. They give the
quotient a smooth structure for which the projection is a
smooth sphere bundle. The base is a
connected one-dimensional manifold without boundary, hence
an open interval or a circle. Over an interval the bundle
is trivial.

If the base is a circle, then $V$ is compact. Being both open and closed
in the connected manifold $M$, it equals $M$.
In this case $(b/|b|)N$ is a global unit normal, so $M$ is
orientable. The monodromy of the sphere bundle therefore
preserves orientation and is isotopic to the identity by
Smale's theorem~\cite{Smale}.
\end{proof}

\section{The global classification}\label{sec:classification}

Let $f:M^3\to\mathbb R^4$ be as in Theorem~\ref{thm:classification}.
By Theorem~\ref{thm:rigidity}, $f$ is quasi-umbilical. We use the
notation of Section~\ref{sec:global-geometry}. We shall cut $M$
along finitely many leaves of $\mathcal F$ and show that the resulting
manifold is conformally equivalent to the complement of finitely
many open round balls in $\mathbb S^3$.

\subsection{Cutting along the principal leaves}

We adapt the height function argument of do Carmo, Dajczer and
Mercuri~\cite[\S5]{DDM}. The following consequence of Morse theory
for manifolds with boundary allows us to work directly on the pieces
obtained by cutting along the principal leaves.

\begin{lemma}\label{lem:boundary-morse}
Let $Y$ be a compact connected three-manifold with possibly empty
boundary, and let $h:Y\to\mathbb R$ be smooth with $dh\ne0$ along
$\partial Y$. Suppose that both $h|_{\operatorname{int}Y}$ and
$h|_{\partial Y}$ are Morse functions with no critical points of
index one. Then $Y$ is simply connected.
\end{lemma}

\begin{proof}
By Morse theory for manifolds with boundary
(cf.~\cite[\S2.4]{Laudenbach}), $Y$ has the homotopy type of a CW
complex $K$ with one cell for each interior critical point of $h$
and each critical point of $h|_{\partial Y}$ at which the gradient
of $h$ points inward. The dimension of the cell is the index of $h$
in the interior and that of $h|_{\partial Y}$ on the boundary.
Indeed, in an inward coordinate $t\geq0$ the local model at a
boundary critical point is $h(p)+Q(y)\pm t$, with $Q$ a nondegenerate
quadratic form. Only the plus sign contributes a cell to the
sublevel sets, of dimension equal to the index of $Q$.

By hypothesis, $K$ has no one-cells. Attaching cells of dimension
at least two cannot join distinct components, since their attaching
spheres are connected. Thus connectedness of $K$ implies that its
one-skeleton consists of a single point. By cellular approximation,
every loop in $K$ is homotopic to a loop in this one-skeleton.
Hence $Y$ is simply connected.
\end{proof}

\begin{proposition}\label{prop:simply-connected-cut}
There exist finitely many distinct leaves $L_1,\ldots,L_k$ of
$\mathcal F$, possibly none, such that the manifold $X$ obtained
by cutting $M$ along these leaves is connected and simply connected.
\end{proposition}

\begin{figure}[htbp]
\centering
\begingroup
\setlength{\unitlength}{1pt}
\footnotesize
\newcommand{\glabel}[3]{\put(#1,#2){\makebox(0,0){#3}}}
\newcommand{\gnode}[3]{\put(#1,#2){\circle{19}}\glabel{#1}{#2}{$Y_{#3}$}}
\newcommand{\gtree}[1]{%
  \linethickness{#1}%
  \Line(9.5,62)(66.5,62)\Line(76,52.5)(76,9.5)\Line(66.5,0)(9.5,0)%
  \linethickness{.8pt}\gnode{0}{62}{1}\gnode{76}{62}{2}\gnode{76}{0}{3}\gnode{0}{0}{4}%
  \glabel{38}{72}{$\Sigma_1$}\glabel{89}{31}{$\Sigma_2$}%
  \glabel{38}{-10}{$\Sigma_3$}\glabel{-13}{31}{$\Sigma_4$}%
  \glabel{47}{39}{$\Sigma_5$}}
\newcommand{\gport}[4]{%
  \put(#1,#2){\circle{15}}\put(#1,#2){\oval(14.5,4.5)[b]}%
  \put(#1,#2){\qbezier[5](-7,0)(0,4.5)(7,0)}%
  \glabel{#1}{#3}{$#4$}}
\begin{picture}(426,145)
  \glabel{62}{137}{\bfseries (a) Dual graph}
  \glabel{213}{137}{\bfseries (b) Spanning tree}
  \glabel{364}{137}{\bfseries (c) After regluing}
  \put(24,44){\gtree{.85pt}\Line(0,9.5)(0,52.5)\Line(7.4,56)(68.6,6)}
  \put(175,44){\gtree{1.3pt}\linethickness{.9pt}%
    \multiput(0,10)(0,6){7}{\line(0,1){3.7}}%
    \multiput(7.4,56)(5.3,-4.33){12}{\Line(0,0)(3.3,-2.7)}}
  \put(127,75){\vector(1,0){21}}\put(278,75){\vector(1,0){21}}
  \put(364,75){\linethickness{.7pt}\circle{25}}
  \glabel{364}{75}{\normalsize $X$}
  \multiput(353.7,82.5)(-4.95,3.6){5}{\Line(0,0)(-3.1,2.25)}
  \multiput(374.3,82.5)(4.95,3.6){5}{\Line(0,0)(3.1,2.25)}
  \multiput(353.7,67.5)(-4.95,-3.6){5}{\Line(0,0)(-3.1,-2.25)}
  \multiput(374.3,67.5)(4.95,-3.6){5}{\Line(0,0)(3.1,-2.25)}
  \gport{325}{103}{119}{L_1^-}\gport{403}{103}{119}{L_2^-}
  \gport{325}{47}{30}{L_1^+}\gport{403}{47}{30}{L_2^+}
  \glabel{62}{6}{4 pieces, 5 cuts}
  \glabel{213}{6}{Reglue along $\Sigma_1,\Sigma_2,\Sigma_3$}
  \glabel{364}{6}{$L_1=\Sigma_4,\quad L_2=\Sigma_5$}
\end{picture}
\endgroup
\caption{The dual graph of the cut manifold and
    the choice of a spanning tree. In this example,
    regluing along $\Sigma_1,\Sigma_2,\Sigma_3$ yields
    a connected and simply connected manifold $X$,
    with the remaining cuts corresponding to
    $L_1=\Sigma_4$ and $L_2=\Sigma_5$.}
    \label{fig:spanning-tree}
\end{figure}
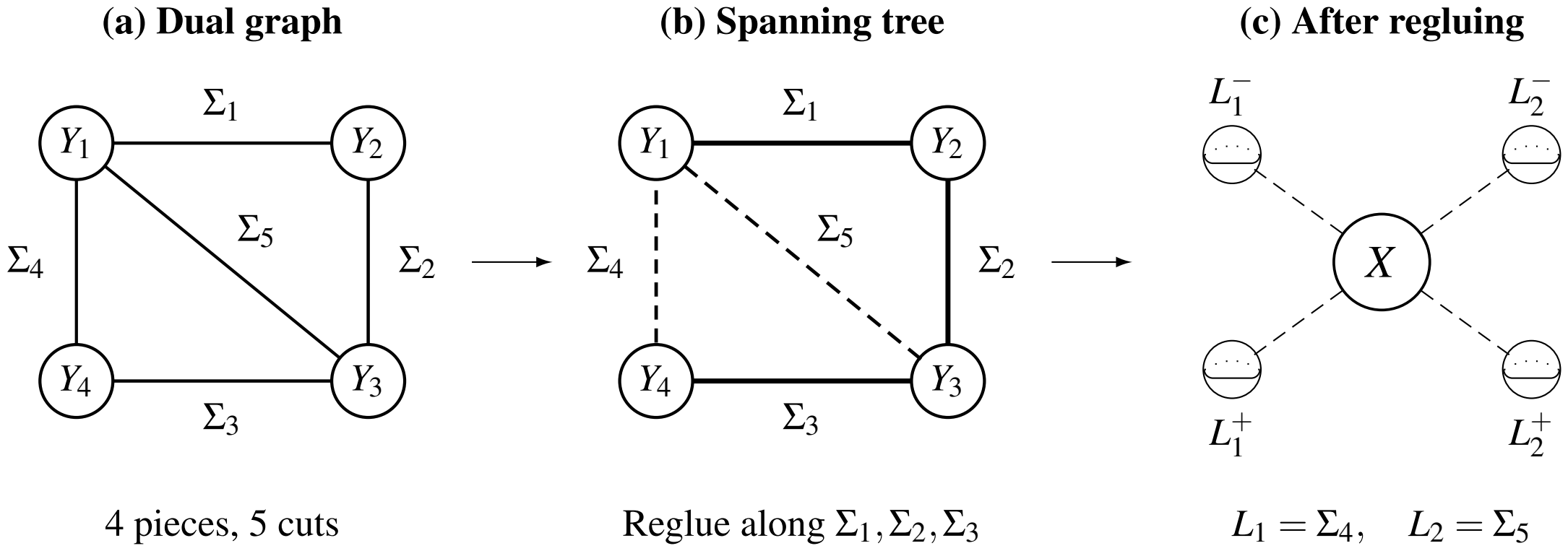

\begin{proof}
Let $\nu^1 f$ denote the unit normal bundle of $f$ and consider
the Gauss map
\[
    G:\nu^1 f\longrightarrow\mathbb S^3,\qquad (p,N)\longmapsto N.
\]
By Sard's theorem, we may choose a regular value $\xi\in\mathbb S^3$
of $G$. We claim that the height function $h=\langle f,\xi\rangle$
is Morse.

Since $dh_p(X)=\langle df_p(X),\xi\rangle$, a point $p\in M$ is
critical for $h$ if and only if $\xi$ is a unit normal to $f$ at $p$.
At such a point, choose a local unit normal field $N$ with $N(p)=\xi$.
By the Weingarten formula, the differential of $G$ on the corresponding
local sheet is given by $dN_p(X)=-df_p(S_\xi X)$. As $\xi$ is a
regular value of $G$, the shape operator $S_\xi$ is nonsingular.
The Gauss formula gives
$\operatorname{Hess}_p h(X,Y)=\langle S_\xi X,Y\rangle$.
Thus every critical point of $h$ is nondegenerate. This argument
does not require orientability.

At an umbilic point, a nonsingular Hessian of this form is definite.
Consequently, every saddle point of $h$ belongs to $\mathcal V$.
If there are none, Lemma~\ref{lem:boundary-morse} applies directly
to $M$ and no cuts are needed.
Since $M$ is compact and $h$ is Morse, there are only finitely many
critical points. Let $\Sigma_1,\ldots,\Sigma_m$ denote the distinct
leaves containing the saddle points.

If $p\in\Sigma_j$ is a saddle point, then $dh_p=0$. Hence for
$X,Y\in T_p\Sigma_j$,
\[
 \operatorname{Hess}_p(h|_{\Sigma_j})(X,Y)
 =\operatorname{Hess}_p h(X,Y)
 =\lambda_\xi(p)\langle X,Y\rangle,
\]
where $\lambda_\xi(p)$ is the double eigenvalue of $S_\xi$.
Since $S_\xi$ is nonsingular, $\lambda_\xi(p)\ne0$.
In particular, $h|_{\Sigma_j}$ is nonconstant.

Choose pairwise disjoint product neighborhoods of the $\Sigma_j$
as in Lemma~\ref{lem:round-family}. In each such neighborhood,
\[
 h(t,\omega)=\langle c(t),\xi\rangle+r(t)\langle E(t)^*\xi,\omega\rangle.
\]
Since $h|_{\Sigma_j}$ is nonconstant, $E(0)^*\xi\ne0$. After shrinking
the neighborhoods, we may therefore assume that $E(t)^*\xi\ne0$
throughout. On each nearby leaf the two critical points occur at
$\omega=\pm E(t)^*\xi/|E(t)^*\xi|$. They are a nondegenerate maximum
and minimum, of indices two and zero, respectively.

Remove a sufficiently small open product neighborhood of each
$\Sigma_j$, choosing its two boundary leaves disjoint from the
critical set of $h$. On every remaining component $Y$, the interior
critical points have indices zero and three, while the critical
points of $h|_{\partial Y}$ have indices zero and two. Moreover,
$dh\ne0$ along $\partial Y$. Lemma~\ref{lem:boundary-morse} therefore
implies that $Y$ is simply connected. Removing the open products
merely shortens the boundary collars of the cut manifold. Thus each
component obtained by cutting along $\Sigma_1,\ldots,\Sigma_m$ is
simply connected.

Consider the finite dual graph whose vertices are the components
of the cut manifold and whose edges are the leaves $\Sigma_j$.
Each edge joins the components on the two sides of the corresponding
leaf. Loops and multiple edges are allowed. The graph is connected
since $M$ is connected.

Choose a spanning tree and undo the cuts corresponding to its edges,
one at a time, as illustrated in Figure~\ref{fig:spanning-tree}.
Since the tree contains no cycles, each gluing joins two previously
disjoint components along a two-sphere. Applying the Seifert--van
Kampen theorem to collar neighborhoods shows that the resulting
component is again simply connected. Since the tree contains all
vertices and is connected, the final manifold $X$ is connected
and simply connected. The remaining edges correspond to the
required leaves $L_1,\ldots,L_k$.
\end{proof}

\begin{corollary}\label{cor:first-betti-number}
Let $L_1,\ldots,L_k$ be the leaves obtained in
Proposition~\ref{prop:simply-connected-cut}. Then
$H_1(M;\mathbb Z)\cong\mathbb Z^k$. In particular, $b_1(M)=k$.
\end{corollary}

\begin{proof}
If $k=0$, then $M=X$ is simply connected and the conclusion follows.
Suppose $k\geq1$. Choose pairwise disjoint product neighborhoods
$U_i\cong(-\varepsilon,\varepsilon)\times L_i$ and put
\[
    A=M\setminus\bigcup_{i=1}^k L_i,\qquad U=\bigcup_{i=1}^k U_i.
\]
Since $A$ is diffeomorphic to the interior of $X$, pushing the
boundary inward along a collar shows that $A$ is homotopy equivalent
to $X$. Thus $A$ is simply connected, and each $U_i$ is homotopy
equivalent to $\mathbb S^2$. In particular, $H_1(A)=H_1(U)=0$,
where homology is taken with integer coefficients.

The spaces $A$, $U$ and $A\cap U$ have $1$, $k$ and $2k$ components,
respectively. The Mayer--Vietoris sequence for $M=A\cup U$ gives
\[
  0\longrightarrow H_1(M)\longrightarrow \mathbb Z^{2k}
  \longrightarrow \mathbb Z^{k+1}\longrightarrow \mathbb Z
  \longrightarrow 0.
\]
By exactness, $\operatorname{rank}H_1(M)=2k-(k+1)+1=k$.
As a subgroup of $\mathbb Z^{2k}$, $H_1(M)$ is free abelian.
\end{proof}

\subsection{The conformal development of the cut manifold}
\label{subsec:development}

Let $\pi:X\to M$ be the natural cutting map and denote the two copies
of $L_i$ in $\partial X$ by $L_i^-$ and $L_i^+$. We equip $X$ with
the metric $g_X=\pi^*g$.

Let $P:\widetilde M\to M$ be the universal covering. Since $M$ is
locally conformally flat, there exists a conformal developing map
$\dev:\widetilde M\to\mathbb S^3$, unique up to postcomposition by a
M\"obius transformation (cf.~\cite[\S1]{SchoenYau}). Moreover, there
is a holonomy representation $\rho:\Deck(P)\to\Conf(\mathbb S^3)$
such that
\begin{equation}\label{eq:developing-equivariance}
    \dev\circ\tau=\rho(\tau)\circ\dev
    \qquad\text{for every }\tau\in\Deck(P).
\end{equation}
Here $\Conf(\mathbb S^3)$ denotes the full M\"obius group, including
orientation-reversing transformations.

By Proposition~\ref{prop:simply-connected-cut}, $X$ is simply
connected. Hence $\pi$ admits a lift $\widetilde\pi:X\to\widetilde M$
satisfying $P\circ\widetilde\pi=\pi$. Define
\begin{equation}\label{eq:cut-development}
    \mathcal D=\dev\circ\widetilde\pi:X\longrightarrow\mathbb S^3.
\end{equation}
In product coordinates at a cut, $\pi$ is the inclusion of a half
neighborhood into a full neighborhood. Thus $d\pi$ is nonsingular
even at the boundary. Since $P$ is a local isometry for the lifted
metric, $\mathcal D$ is a smooth conformal immersion up to the boundary.

\begin{lemma}\label{lem:round-boundary}
Let $X$ be a Riemannian three-manifold with boundary and let
$\mathcal D:X\to\mathbb S^3$ be a smooth conformal immersion.
If $\Sigma$ is a compact totally umbilical boundary component of $X$,
then $\mathcal D|_\Sigma$ is a diffeomorphism onto a round two-sphere
in $\mathbb S^3$.
\end{lemma}

\begin{proof}
A conformal change of metric multiplies the trace-free second
fundamental form by a positive function. Thus total umbilicity is
conformally invariant, and $F_0=\mathcal D|_\Sigma$ is a totally
umbilical immersion into $\mathbb S^3$.

Let $\nu$ be the outward unit normal to $\Sigma$ in $X$ and set
$n=d\mathcal D(\nu)/|d\mathcal D(\nu)|$. By conformality, $n$ is a
unit normal field along $F_0$ in $\mathbb S^3$. Its shape operator
satisfies $S_n=\alpha I$ for some smooth function $\alpha$ on $\Sigma$.
The Codazzi equation gives
\[
    V(\alpha)W=W(\alpha)V,\qquad V,W\in T\Sigma,
\]
so $\alpha$ is constant. By the Gauss and Weingarten formulas,
for every $V\in T\Sigma$,
\[
\begin{aligned}
    dn(V)&=\nabla^{\mathbb S^3}_V n-\langle dF_0(V),n\rangle F_0\\
         &=-dF_0(S_nV)=-\alpha\,dF_0(V).
\end{aligned}
\]
It follows that $d(n+\alpha F_0)=0$ in $\mathbb R^4$.
Consequently, $a=n+\alpha F_0$ is a constant vector satisfying
$|a|^2=1+\alpha^2$ and $\langle F_0,a\rangle=\alpha$.
Hence $F_0(\Sigma)$ lies in the round two-sphere
\[
    S=\{z\in\mathbb S^3:\langle z,a\rangle=\alpha\}.
\]
Since $F_0$ is an immersion and $\dim\Sigma=\dim S=2$,
$d(F_0)_p:T_p\Sigma\to T_{F_0(p)}S$ is an isomorphism for every $p$.
The inverse function theorem makes $F_0:\Sigma\to S$ a local
diffeomorphism. Compactness of $\Sigma$
makes it proper, so its image is both open and closed in the connected
sphere $S$. Thus $F_0$ is a covering of $S$. Since $\Sigma$ is
connected and $S$ is simply connected, $F_0$ is a diffeomorphism.
\end{proof}

By Lemma~\ref{lem:principal-foliation}, each boundary component of
the cut manifold is totally umbilical. Lemma~\ref{lem:round-boundary}
therefore applies to each of them. To establish global injectivity
we use the following filling argument.

\begin{lemma}\label{lem:filling-balls}
Let $X$ be a compact connected three-manifold with possibly empty
boundary, and let $\mathcal D:X\to\mathbb S^3$ be a smooth map with
nonsingular differential everywhere. Suppose that $\mathcal D$ maps
each boundary component diffeomorphically onto a round two-sphere.
Then $\mathcal D$ is a diffeomorphism onto $\mathbb S^3$ minus
finitely many open round balls with pairwise disjoint closures.
\end{lemma}

\begin{proof}
Write $\partial X=\bigsqcup_{j=1}^m\Sigma_j$ and set
$S_j=\mathcal D(\Sigma_j)$. At each point of $\Sigma_j$, apply the
inverse function theorem to a smooth extension of $\mathcal D$ in a
boundary chart. This identifies a neighborhood in $X$ diffeomorphically
with a one-sided neighborhood of $S_j$.

Choose an auxiliary metric on $X$. Let $\nu_j$ be the inward unit
normal to $\Sigma_j$ and $n_j$ a unit normal to $S_j$ in $\mathbb S^3$.
Nonsingularity gives
\[
 d\mathcal D_p(\nu_j)\notin
 d\mathcal D_p(T_p\Sigma_j)=T_{\mathcal D(p)}S_j,\qquad p\in\Sigma_j.
\]
Thus $p\mapsto\langle d\mathcal D_p(\nu_j),n_j(\mathcal D(p))\rangle$
is nowhere zero and has constant sign on $\Sigma_j$. Reversing $n_j$
if necessary, we may assume that this sign is positive.
Let $B_j$ be the closed round ball bounded by $S_j$ with outward unit
normal $n_j$. Then $\mathcal D$ maps the interior of $X$ near
$\Sigma_j$ into the exterior of $B_j$.

Take an abstract copy $\widetilde B_j$ of each $B_j$, with natural
identification $\iota_j:\widetilde B_j\to B_j$. Attach it to $X$ by
\[
  \varphi_j=\iota_j^{-1}\circ\mathcal D|_{\Sigma_j}:
      \Sigma_j\longrightarrow\partial\widetilde B_j.
\]
No disjointness of the balls $B_j$ in $\mathbb S^3$ is assumed.
Denote the resulting closed connected topological manifold by
$\widehat X$ and define
\[
 \widehat{\mathcal D}:\widehat X\longrightarrow\mathbb S^3,\qquad
 \widehat{\mathcal D}|_X=\mathcal D,\quad
 \widehat{\mathcal D}|_{\widetilde B_j}=\iota_j.
\]
The maps agree on each gluing sphere and so define a continuous map.
For $p\in\Sigma_j$, take a sufficiently small open neighborhood $V$
of $\mathcal D(p)$. Near $p$ the two sides map homeomorphically
onto $V\setminus\operatorname{int}B_j$ and $V\cap B_j$, respectively.
Their inverses agree on $V\cap S_j$ and give a continuous local
inverse. Thus $\widehat{\mathcal D}$ is a local homeomorphism.

Its image is open by local homeomorphism and closed by compactness.
Thus $\widehat{\mathcal D}$ is surjective, and as a proper local
homeomorphism it is a covering of $\mathbb S^3$.
Since $\widehat X$ is connected and $\mathbb S^3$ is simply
connected, it is a homeomorphism. In particular, the images of
the disjoint attached balls are pairwise disjoint, and
$\mathcal D$ is injective with
\[
    \mathcal D(X)=\mathbb S^3\setminus
                     \bigcup_{j=1}^m\operatorname{int}B_j.
\]
The local inverses of $\mathcal D$ are smooth up to the boundary
by the same boundary charts. This proves the assertion, including
the case $m=0$.
\end{proof}

Applying Lemma~\ref{lem:filling-balls} to \eqref{eq:cut-development}
gives the following result.

\begin{proposition}\label{prop:round-domain}
There exist $2k$ pairwise disjoint closed round balls
$B_i^\pm\subset\mathbb S^3$, $1\leq i\leq k$, such that
$\mathcal D$ maps $X$ conformally and diffeomorphically onto
\begin{equation}\label{eq:round-domain}
 F=\mathbb S^3\setminus\bigcup_{i=1}^k
    \bigl(\operatorname{int}B_i^-\cup\operatorname{int}B_i^+\bigr),
\end{equation}
with $\mathcal D(L_i^\pm)=\partial B_i^\pm$.
\end{proposition}

In particular, if $k=0$, then $X=M$ and $\mathcal D$ is a conformal
diffeomorphism of $M$ onto the standard three-sphere. In the next
subsection we assume $k\geq1$.

\subsection{The Schottky representation}\label{subsec:schottky}

A subgroup $\Gamma$ of the M\"obius group of $\mathbb S^3$ is called
a \emph{classical Schottky group of rank $k$} if it admits generators
$\gamma_1,\ldots,\gamma_k$ and $2k$ pairwise disjoint closed round
balls $B_i^\pm$ such that
\[
  \gamma_i\bigl(\mathbb S^3\setminus\operatorname{int}B_i^-\bigr)
      =B_i^+,\qquad 1\leq i\leq k.
\]
The quotient of its domain of discontinuity by $\Gamma$ is called a
classical Schottky manifold. We use the full M\"obius group, allowing
orientation-reversing generators (cf.~\cite[\S7]{Kapovich}).

For $1\leq i\leq k$, let $j_i:L_i^-\to L_i^+$ denote the natural
identification of the two copies of $L_i$, so that
$\pi\circ j_i=\pi|_{L_i^-}$. We show that these identifications
are realized by M\"obius transformations pairing the balls in
Proposition~\ref{prop:round-domain}.

\begin{proposition}\label{prop:schottky-pairing}
For each $i$ there exists a M\"obius transformation $\gamma_i$ of
$\mathbb S^3$ satisfying
\begin{equation}\label{eq:schottky-pairing}
  \gamma_i\bigl(\mathbb S^3\setminus\operatorname{int}B_i^-\bigr)=B_i^+
\end{equation}
and $\mathcal D\circ j_i=\gamma_i\circ\mathcal D|_{L_i^-}$.
\end{proposition}

\begin{proof}
Choose pairwise disjoint product neighborhoods
$U_i\cong(-\varepsilon,\varepsilon)\times L_i$ of the cut leaves
in $M$. Then $\pi^{-1}(U_i)=C_i^-\sqcup C_i^+$, where $C_i^\pm$
are collars of $L_i^\pm$ in $X$. Write $U_i^\pm$ for the components
of $U_i\setminus L_i$, labeled so that
$\pi(C_i^\pm)=U_i^\pm\cup L_i$.

Since $U_i$ is simply connected, the inclusion $U_i\hookrightarrow M$
admits a lift $s_i:U_i\to\widetilde M$. Fix $p_-\in C_i^-$ and
choose $s_i$ so that $s_i(\pi(p_-))=\widetilde\pi(p_-)$.
Since $P\circ s_i\circ\pi=\pi=P\circ\widetilde\pi$, uniqueness
of lifts on the connected collar $C_i^-$ gives
$s_i\circ\pi=\widetilde\pi$ there.

Now fix $p_+\in C_i^+$. The points $s_i(\pi(p_+))$ and
$\widetilde\pi(p_+)$ lie in the same fiber of the universal
covering $P$. Thus there exists a deck transformation $\tau_i$
with $\tau_i(s_i(\pi(p_+)))=\widetilde\pi(p_+)$.
Applying uniqueness of lifts on $C_i^+$ gives
\[
 \widetilde\pi=
 \begin{cases}
     s_i\circ\pi & \text{on }C_i^-,\\
     \tau_i\circ s_i\circ\pi & \text{on }C_i^+.
 \end{cases}
\]
Set $\psi_i=\dev\circ s_i$ and $\gamma_i=\rho(\tau_i)$.
Since $s_i$ is a local isometry for the lifted metric, $\psi_i$ is
a local conformal diffeomorphism on all of $U_i$.
By \eqref{eq:developing-equivariance},
\begin{equation}\label{eq:collar-development}
 \mathcal D=
 \begin{cases}
     \psi_i\circ\pi & \text{on }C_i^-,\\
     \gamma_i\circ\psi_i\circ\pi & \text{on }C_i^+.
 \end{cases}
\end{equation}
In particular, for $p\in L_i^-$ we have
\[
 \mathcal D(j_i(p))
 =\gamma_i\bigl(\psi_i(\pi(j_i(p)))\bigr)
 =\gamma_i\bigl(\psi_i(\pi(p))\bigr)
 =\gamma_i(\mathcal D(p)).
\]
Thus $\gamma_i$ induces the prescribed identification and maps
$\partial B_i^-$ onto $\partial B_i^+$.

It remains to determine the corresponding sides of these spheres.
By \eqref{eq:collar-development},
\[
 \psi_i(U_i^-)\subset\operatorname{int}F,\qquad
 \gamma_i(\psi_i(U_i^+))\subset\operatorname{int}F.
\]
Since $\psi_i$ is a local diffeomorphism across $L_i$ and
$\psi_i(L_i)=\partial B_i^-$, the two sides of $L_i$ map locally
to opposite sides of $\partial B_i^-$. The minus side lies outside
$B_i^-$. Thus, after shrinking $U_i$ by compactness of $L_i$,
we have $\psi_i(U_i^+)\subset\operatorname{int}B_i^-$.
For $p\in U_i^+$ the point $\psi_i(p)$ therefore lies in
$\operatorname{int}B_i^-$ and its image under $\gamma_i$ lies
outside $B_i^+$. A homeomorphism of the two sphere complements
maps connected components onto connected components. Hence
\[
     \gamma_i(\operatorname{int}B_i^-)=\mathbb S^3\setminus B_i^+,
\]
which is equivalent to \eqref{eq:schottky-pairing}.
\end{proof}

Let $\Gamma=\langle\gamma_1,\ldots,\gamma_k\rangle$.
Since the closed round balls $B_i^\pm$ are pairwise disjoint,
\eqref{eq:schottky-pairing} exhibits $\Gamma$ as a classical
Schottky group. In fact, $\Gamma$ is the full holonomy image.
To see this, fix a base point off the cut leaves and represent a
based loop by a smooth loop transverse to them. It has only finitely
many crossings. Each segment between crossings lifts through
$\widetilde\pi$ up to a deck transformation. At a crossing the
relation $\widetilde\pi(j_i(p))=\tau_i\widetilde\pi(p)$ shows that
the next deck transformation is obtained by right multiplication
by $\tau_i$ or $\tau_i^{-1}$. Since every deck transformation
arises from a based loop, the $\tau_i$ generate $\Deck(P)$.
Applying $\rho$ gives $\rho(\Deck(P))=\Gamma$.

Let $\Omega$ denote the domain of discontinuity of $\Gamma$, the
largest open subset of $\mathbb S^3$ on which the action is properly
discontinuous.

\begin{proposition}\label{prop:schottky-quotient}
The group $\Gamma$ acts freely and properly discontinuously on
$\Omega$, with $F$ as a closed fundamental region. Moreover, $M$
is conformally diffeomorphic to $\Omega/\Gamma$.
\end{proposition}

\begin{proof}
Let $\mathcal S$ be the alphabet of the $2k$ formal letters
$\gamma_i^{\pm1}$, acting by the indicated transformations.
Set $B_{\gamma_i}=B_i^+$ and $B_{\gamma_i^{-1}}=B_i^-$.
The side-pairing relations take the uniform form
\begin{equation}\label{eq:schottky-letters}
 a\bigl(\mathbb S^3\setminus\operatorname{int}B_{a^{-1}}\bigr)
     = B_a,\qquad a\in\mathcal S.
\end{equation}
Disjointness of the closed balls implies that
\[
 a(F)\subset B_a,\qquad a(B_b)\subset\operatorname{int}B_a
                   \quad\text{whenever }b\ne a^{-1}.
\]
For one letter $a$, we have $a(\partial B_{a^{-1}})=\partial B_a$
and hence $F\cap a(F)=\partial B_a$. For a reduced word
$w=a_1\cdots a_m$ of length $m\geq2$, successive applications
of the inclusions above give
\[
  w(F)\subset a_1(B_{a_2})\subset\operatorname{int} B_{a_1}.
\]
Thus no nonempty reduced word represents the identity. It follows
that $\Gamma$ is freely generated by $\gamma_1,\ldots,\gamma_k$.
Moreover, for every nontrivial $w\in\Gamma$,
\begin{equation}\label{eq:schottky-intersections}
 F\cap w(F)=
 \begin{cases}
   \partial B_a & \text{if }w=a\in\mathcal S,\\
   \varnothing & \text{if }|w|\geq2,
 \end{cases}
\end{equation}
where $|w|$ denotes reduced word length.

By the classical Schottky construction
\cite[\S7, pp.~508--509]{Kapovich}, applied with the generators
$\gamma_i^{-1}$ in the convention used there, $\Gamma$ is discrete
and $F_0=F\setminus\bigcup_{i=1}^k\partial B_i^+$ is a fundamental
domain for its action on $\Omega$. Since
$\partial B_i^+=\gamma_i(\partial B_i^-)$ and
$\partial B_i^-\subset F_0$, we have
\[
   F_0\subset F\subset\bigcup_{\gamma\in\Gamma}\gamma(F_0)=\Omega.
\]
By invariance of $\Omega$, it follows that
\begin{equation}\label{eq:schottky-domain}
      \Omega=\bigcup_{\gamma\in\Gamma}\gamma(F).
\end{equation}
By \eqref{eq:schottky-intersections}, distinct translates have
disjoint interiors. Thus $F$ is a closed fundamental region.
Proper discontinuity implies that point stabilizers are finite.
Since a free group is torsion-free, they are trivial.

Let $q:\Omega\to\Omega/\Gamma$ be the quotient map. The free,
properly discontinuous action by conformal transformations induces
a conformal structure on $\Omega/\Gamma$ for which $q$ is a local
conformal diffeomorphism. By Proposition~\ref{prop:schottky-pairing},
\[
  q\circ\mathcal D\circ j_i
   =q\circ\gamma_i\circ\mathcal D|_{L_i^-}
   =q\circ\mathcal D|_{L_i^-}.
\]
Thus $q\circ\mathcal D$ descends to a continuous map
\[
    \Phi:M\longrightarrow\Omega/\Gamma,\qquad
    \Phi\circ\pi=q\circ\mathcal D.
\]

We first show that $\Phi$ is a local homeomorphism. Away from the
cut leaves, $\Phi$ is locally given by $q\circ\mathcal D\circ\pi^{-1}$
and hence is a local conformal diffeomorphism. Near $L_i$,
\eqref{eq:collar-development} gives
$\psi_i(U_i)\subset F\cup\gamma_i^{-1}(F)\subset\Omega$.
Since $q\circ\gamma_i=q$, both expressions in
\eqref{eq:collar-development} yield $\Phi|_{U_i}=q\circ\psi_i$.
Thus $\Phi$ is a local conformal diffeomorphism throughout $M$
and, in particular, a local homeomorphism.

By \eqref{eq:schottky-domain}, every $\Gamma$-orbit in $\Omega$
meets $F$ at least once. Hence $\Phi(M)=q(\mathcal D(X))=q(F)
=\Omega/\Gamma$, which proves surjectivity.

For injectivity, let $p_1,p_2\in X$ satisfy
$\Phi(\pi(p_1))=\Phi(\pi(p_2))$. Then
$\mathcal D(p_2)=\gamma(\mathcal D(p_1))$ for some $\gamma\in\Gamma$.
If $\gamma$ is the identity, then $p_1=p_2$. Otherwise,
$F\cap\gamma(F)\ne\varnothing$, so by
\eqref{eq:schottky-intersections} we may assume, after interchanging
$p_1$ and $p_2$ if necessary, that $\gamma=\gamma_i$ for some $i$.
Applying the same formula to $\gamma_i$ and $\gamma_i^{-1}$ shows
that $p_2\in L_i^+$ and $p_1\in L_i^-$. Consequently,
\[
 \mathcal D(p_2)=\gamma_i(\mathcal D(p_1))=\mathcal D(j_i(p_1)).
\]
Since $\mathcal D$ is injective, $p_2=j_i(p_1)$ and
$\pi(p_1)=\pi(p_2)$. Being a bijective local homeomorphism,
$\Phi$ is a homeomorphism. Its local conformal inverses therefore
give a global conformal inverse.
\end{proof}

By Corollary~\ref{cor:first-betti-number}, the rank of $\Gamma$ is
$k=b_1(M)$. Together with the case $k=0$ established in
Section~\ref{subsec:development}, this proves assertion~(3)
of Theorem~\ref{thm:classification}.

\subsection{The diffeomorphism type}\label{subsec:type}

Having established the conformal classification,
we now determine the diffeomorphism type of $M$
from the boundary identifications of the domain $F$
in \eqref{eq:round-domain}.
For this purpose, it suffices to consider the
boundary pairings as diffeomorphisms of two-spheres. Write
\[
 E_+=\mathbb S^2\times\mathbb S^1,\qquad
 E_-=\mathbb S^2\widetilde{\times}\mathbb S^1
\]
for the trivial and nontrivial $\mathbb S^2$-bundles over
$\mathbb S^1$, respectively.

\begin{lemma}\label{lem:sphere-pairing-topology}
Let $F$ be obtained from $\mathbb S^3$ by removing the interiors of
$2k$ pairwise disjoint smoothly embedded closed three-balls
$B_i^\pm$, $1\leq i\leq k$, where $k\geq1$. Suppose $M$ is obtained
from $F$ by identifying the boundary spheres in pairs by
diffeomorphisms $\beta_i:\partial B_i^-\to\partial B_i^+$.
Then
\[
 M\cong\mathop{\#}_{i=1}^k E_i,\qquad
 E_i\cong
 \begin{cases}
 E_+ & \text{if }\deg\beta_i=-1,\\
 E_- & \text{if }\deg\beta_i=1,
 \end{cases}
\]
where the boundary spheres carry the orientations induced by an
orientation of $F$.
\end{lemma}

\begin{proof}
For each $i$, choose a smoothly embedded arc $\alpha_i$ in $F$
joining $\partial B_i^-$ to $\partial B_i^+$ transversely, with
interior in $\operatorname{int}F$. By general position these arcs
may be chosen pairwise disjoint. A small regular neighborhood
$C_i$ of $B_i^-\cup\alpha_i\cup B_i^+$ in $\mathbb S^3$ is a
three-ball, since it consists of two balls joined by a single
one-handle. Choose these neighborhoods pairwise disjoint and put
\[
 W_i=C_i\setminus
      \bigl(\operatorname{int}B_i^-\cup\operatorname{int}B_i^+\bigr).
\]
Identify the two inner boundary spheres of $W_i$ by $\beta_i$.
The resulting manifold $V_i$ has just one boundary component,
$\partial C_i$.

Let $E_i$ be obtained by capping $\partial V_i$ with a three-ball.
Equivalently, we may cap $\partial C_i$ first, using the complementary
ball in $\mathbb S^3$, and then perform the identification by
$\beta_i$. Here we use the smooth three-dimensional Schoenflies
theorem (see \cite[Theorem~1.1]{Hatcher3M}).
Before the identification we have
\[
 \mathbb S^3\setminus
 \bigl(\operatorname{int}B_i^-\cup\operatorname{int}B_i^+\bigr)
       \cong\mathbb S^2\times[0,1].
\]
Indeed, the two balls can be shrunk and moved by an ambient isotopy
to small round balls about antipodal points. Thus $E_i$ is the
mapping torus of a diffeomorphism of $\mathbb S^2$.

By Smale's theorem~\cite{Smale}, each such diffeomorphism is isotopic
to the identity or to a reflection. Isotopic monodromies give
diffeomorphic mapping tori, so $E_i$ is diffeomorphic to $E_+$ or
$E_-$. An orientation extends across the glued sphere precisely
when $\beta_i$ reverses the induced boundary orientations, since
the outward normals of the two ends point in opposite directions
after gluing. Thus $\deg\beta_i=-1$ gives $E_+$, while
$\deg\beta_i=1$ gives $E_-$.

Finally, each $V_i$ is $E_i$ with an open three-ball removed.
Gluing these pieces back along the spheres $\partial C_i$ gives
\[
 M\cong
 \left(\mathbb S^3\setminus\bigcup_{i=1}^k\operatorname{int}C_i\right)
    \cup_{\bigsqcup_i\partial C_i}
    \left(\bigsqcup_{i=1}^k V_i\right)
 \cong\mathop{\#}_{i=1}^k E_i.
 \qedhere
\]
\end{proof}

By Corollary~\ref{cor:first-betti-number}, $k=b_1(M)$.
If $k=0$, then $M$ is diffeomorphic to $\mathbb S^3$ by
Proposition~\ref{prop:round-domain}. Suppose $k\geq1$.
By Proposition~\ref{prop:schottky-pairing}, we may apply
Lemma~\ref{lem:sphere-pairing-topology} to $F$ with
$\beta_i=\gamma_i|_{\partial B_i^-}$.
Indeed, after applying $\gamma_i^{-1}$ on the plus side, the two
collar expressions in \eqref{eq:collar-development} agree locally
with the same smooth map $\psi_i$ across the seam.
If $M$ is orientable, the induced orientation on each punctured
summand extends over its cap. Hence every summand is orientable and
\[
    M\cong\mathop{\#}_{i=1}^k(\mathbb S^2\times\mathbb S^1).
\]

Suppose now that $M$ is nonorientable. Since a connected sum of
orientable manifolds is orientable, at least one summand is
diffeomorphic to $E_-$. Recall that for every closed connected
nonorientable three-manifold $N$, we have $N\#E_-\cong N\#E_+$
(see \cite[\S1.1, p.~10]{Hatcher3M}). In particular, taking $N=E_-$
gives
\[
    E_-\#E_-\cong E_-\#E_+.
\]
Thus whenever two twisted summands occur, we may replace one of
them by a trivial summand without changing the diffeomorphism type
of $M$. Repeating this operation leaves exactly one twisted summand
and preserves the total number of summands. Consequently,
\[
 M\cong\left(\mathop{\#}_{i=1}^{k-1}(\mathbb S^2\times\mathbb S^1)\right)
          \#\,(\mathbb S^2\widetilde{\times}\mathbb S^1).
\]
For $k=1$ this reduces to $M\cong\mathbb S^2\widetilde{\times}\mathbb S^1$.
This proves parts~(1) and~(2) of Theorem~\ref{thm:classification}.

\section{Realization of the diffeomorphism types}
\label{sec:realization}

We prove the converse in Theorem~\ref{thm:classification} by
attaching tubes to a three-sphere by means of rotationally symmetric
collars. This construction realizes the stated smooth types without
prescribing their conformal classes.

We first observe that both rotational hypersurfaces
and tubes of constant radius are quasi-umbilical.
Indeed, for a hypersurface of revolution parametrized by
\[
    F(t,\omega)=(c+r(t)\omega,z(t)),
    \qquad \omega\in\mathbb{S}^2,
\]
a unit normal along a regular orbit has the form
$(A(t)\omega,B(t))$. Differentiating in the angular directions
shows that the shape operator restricts to $-A(t)/r(t)$ times
the identity on the tangent plane to the orbit.

The angular directions are also principal directions with a
common principal curvature on a tube of constant radius.
Let $\gamma$ be a unit speed arc in $\mathbb R^4$ and let
$E_1,E_2,E_3$ be a parallel orthonormal frame of its normal
bundle. Writing $E(s)\omega=\sum_{j=1}^3\omega_jE_j(s)$,
we parametrize the tube by
\begin{equation}
\label{eq:tube-realization}
    F(s,\omega)=\gamma(s)+\rho E(s)\omega,
    \qquad \omega\in\mathbb{S}^2.
\end{equation}
Since the frame is parallel with respect to the normal
connection, we have
\[
    F_s=
    \big(1-\rho\langle\gamma'',E(s)\omega\rangle\big)
    \gamma'.
\]
Thus $F$ is an immersion whenever
$\rho\max|\gamma''|<1$. The vector field
$N=E(s)\omega$ is a unit normal, and the principal
curvature in the two angular directions is $-1/\rho$.

Consider the unit three-sphere centered at $-e_4$.
To create a flat region for attaching the collars,
we replace its upper graph near the origin by
\[
    x_4=\chi(|x|)\big(\sqrt{1-|x|^2}-1\big),
\]
where $0\leq\chi\leq1$ is a smooth cutoff which
vanishes near the origin and is equal to one outside
a sufficiently small neighborhood of the origin.
The resulting embedded
three-sphere is quasi-umbilical by rotational symmetry.
It lies in $\{x_4\leq0\}$ and contains a flat open three-ball
$U$ in $\mathbb R^3\times\{0\}$.

Choose $k$ pairwise disjoint closed round three-balls in $U$ and two distinct points
in the interior of each. For each pair $c_1,c_2$, remove the
open balls of a sufficiently small common radius $R$ centered
at these points. Along the resulting boundary spheres attach
the rotationally symmetric collars
\begin{equation}
\label{eq:rotational-collar}
    F_j(t,\omega)=
    \left(
      c_j+
      \left(R-\int_0^t\cos\theta(s)\,ds\right)\omega,
      \ \varepsilon_j\int_0^t\sin\theta(s)\,ds
    \right),
\end{equation}
where $0\leq t\leq\delta$, $\omega\in\mathbb{S}^2$,
$\varepsilon_j\in\{1,-1\}$, and
$\theta:[0,\delta]\to[0,\pi/2]$ is smooth, nondecreasing,
identically zero near $0$, and identically $\pi/2$ near
$\delta$.

We shall choose the parameters so that
$\rho=R-\int_0^\delta\cos\theta(s)\,ds>0$.
The generating curve has unit speed and its radial coordinate
is at least $\rho$. Thus each collar is regular. It is flat near
its initial boundary and agrees with a straight circular cylinder
of radius $\rho$ directed along $\varepsilon_j e_4$ near its
terminal boundary.

Join the two terminal cylinders by a tube of radius $\rho$
around a smooth regular arc $\gamma$ which is straight
near its endpoints, with initial and terminal unit tangent
vectors $\varepsilon_1e_4$ and $-\varepsilon_2e_4$,
respectively.

For example, before trimming the straight ends to accommodate
the collars, such an arc can be chosen in the form
\[
\begin{aligned}
    \gamma(t)&=\big((1-\eta(t))c_1+\eta(t)c_2,\,z(t)\big),\\
    z(t)&=a\big((1-\eta(t))\varepsilon_1t
               +\eta(t)\varepsilon_2(1-t)\big),
               \qquad 0\leq t\leq1,
\end{aligned}
\]
where $a>0$ and $\eta$ is smooth, equal to zero on
$[0,1/4]$, equal to one on $[3/4,1]$, and strictly
increasing with positive derivative on $(1/4,3/4)$.
Its horizontal derivative is nonzero on $(1/4,3/4)$, and
the two ends are straight vertical segments. Thus the arc
is regular.

Fix the arc first. Choose $\delta<a/8$ and a profile $\theta$ as
above. The terminal heights $\varepsilon_j h$, where
$h=\int_0^\delta\sin\theta(s)\,ds$, lie on the straight ends since
$0<h\leq\delta$. After reparametrizing by arc length, choose
$\rho>0$ with $\rho\max|\gamma''|<1$ and set
$R=\rho+\int_0^\delta\cos\theta(s)\,ds$. Since $R\leq\rho+\delta$,
the removed balls and the collars can be confined to the prescribed
neighborhoods. Trim the straight ends at the terminal heights.
The tube and collars agree with portions of the same straight
cylinders at the seams. They therefore give a smooth quasi-umbilical
immersion.

The boundary identification is determined by parallel
transport in the normal bundle of $\gamma$. Choose the
initial normal frame to be the standard orthonormal frame
of the horizontal $\mathbb{R}^3$.
At the terminal point, the normal frame differs from the
standard horizontal frame by a matrix $Q\in\mathrm{O}(3)$.

Since the orientation of the orthonormal frame
$(E_1,E_2,E_3,\gamma')$ is constant along $\gamma$, the
initial and terminal tangent directions give
\begin{equation}
\label{eq:attaching-sign}
    \det Q=-\varepsilon_1\varepsilon_2.
\end{equation}
Using the parallel frame to identify the ends of the tube
gives the boundary map $\omega\mapsto Q\omega$ in the
horizontal coordinates.

Both removed balls lie in the same oriented flat chart, so their
induced boundary orientations have the same sign relative to the
horizontal spherical coordinates. Inserting the cylinder simply
lengthens a collar. The effective pairing thus has degree
$\det Q=-\varepsilon_1\varepsilon_2$.
By Lemma~\ref{lem:sphere-pairing-topology}, equal signs add a
summand $\mathbb S^2\times\mathbb S^1$, while opposite signs add
a summand $\mathbb S^2\widetilde{\times}\mathbb S^1$.

We first consider the orientable case.
Take $\varepsilon_1=\varepsilon_2=1$ for every pair.
Each arc is embedded, since its horizontal coordinate moves
strictly along the segment from $c_1$ to $c_2$ between the two
straight ends. Distinct pairs have disjoint compact horizontal
projections. For each arc choose $\delta$ and $\rho$ small enough
to preserve these separations and take $\rho$ below its normal
injectivity radius. On $[1/4,3/4]$ we have $z(t)\geq a/4$.
Requiring also $\rho<a/8$ puts the middle tube strictly above
all collars of that pair, whose heights are at most $\delta<a/8$.
Along the straight ends the vertical cylinders meet the collars
only at their common boundaries. The collars themselves are
embedded since their radial coordinate is nonincreasing, their
height is nondecreasing and their profile has unit speed. Their
flat initial portions lie inside the removed balls. Thus the
construction gives an embedding of
$\mathop{\#}_{i=1}^k(\mathbb S^2\times\mathbb S^1)$ into $\mathbb R^4$.

In the nonorientable case, take
$\varepsilon_1=-\varepsilon_2$ for exactly one pair
and $\varepsilon_1=\varepsilon_2=1$ for every other
pair. Then exactly one summand is twisted.
The tubes may intersect the original
hypersurface, but the immersion condition along each tube
still holds. We obtain a smooth immersion
\[
    \left(
    \mathop{\#}_{i=1}^{k-1}
    (\mathbb{S}^2\times\mathbb{S}^1)
    \right)
    \#\,
    (\mathbb{S}^2\widetilde{\times}\mathbb{S}^1)
    \longrightarrow\mathbb{R}^4.
\]

All the hypersurfaces constructed above are
quasi-umbilical and hence locally conformally flat by
Lemma~\ref{lem:quasi-implies-flat}. The case $k=0$ is
realized by the standard round three-sphere. This completes
the proof of Theorem~\ref{thm:classification}.
\hfill$\square$

\medskip
\noindent
\textbf{Declaration of AI use.}
We used ChatGPT (OpenAI, GPT-6.3 Astra) to explore
possible proof strategies, check calculations, and
refine the exposition of the manuscript.
We take full responsibility for the correctness of
the mathematical arguments and the presentation
of the results.

\end{document}